\documentclass[pdflatex,sn-mathphys-num]{sn-jnl}

\usepackage[T1]{fontenc}
\usepackage[utf8]{inputenc}
\usepackage{amsmath,amssymb,amsthm}
\usepackage{enumerate}

\hypersetup{pdftitle={Identifying conductivities with a single boundary current}}

\theoremstyle{thmstyleone}
\newtheorem{theorem}{Theorem}
\newtheorem{lemma}{Lemma}
\newtheorem{corollary}{Corollary}

\newcommand{\N}{\mathbb{N}}
\newcommand{\R}{\mathbb{R}}
\newcommand{\DD}{\mathcal{D}}
\newcommand{\FF}{\mathcal{F}}
\newcommand{\LL}{\mathcal{L}}
\newcommand{\dx}[1][x]{\ensuremath{\,{\rm{d}} #1}}
\newcommand{\Ld}{L_\diamond}
\newcommand{\Hd}{H_\diamond}

\def\norm#1{\hspace{0.2ex} \|#1\| \hspace{0.2ex}} 

\newcommand{\kommentar}[1]{}

\begin{document}
\title[Identifying piecewise polynomial conductivities with a single boundary measurement]{Identifying piecewise polynomial conductivities
with a single boundary measurement}

\author*[1]{\fnm{Bastian} \sur{Harrach}}
\email{harrach@math.uni-frankfurt.de}
\affil[1]{\orgdiv{Institute of Mathematics},
  \orgname{Goethe University Frankfurt},
  \orgaddress{\city{Frankfurt am Main}, \country{Germany}}}
  
\abstract{
We consider the Calder\'on problem (aka inverse conductivity problem) on a bounded Lipschitz
domain in dimension two or higher. A current is applied on a nonempty open
part of the boundary, and the resulting voltage is measured on the same
part. We show that a single current suffices to determine every uniformly positive
conductivity that is polynomial on the cells of a finite polyhedral
subdivision. The current can be chosen independently of the subdivision, the
number of cells and the polynomial degrees. The set of all such
currents is dense. A current drawn from any nondegenerate Gaussian
measure on the space of boundary currents belongs to this set with
probability one.
}
\maketitle

\section{Introduction and main result}
Let $\Omega\subset\mathbb R^d$, $d\geq 2$, be a bounded Lipschitz
domain, and let $\Sigma\subseteq\partial\Omega$ be a non-empty, relatively open boundary part.
Let $\Hd^1(\Omega)$ and $\Ld^2(\Sigma)$ denote the spaces of real-valued $H^1$- and $L^2$-functions with vanishing
integral mean on $\Sigma$. $L^\infty_+(\Omega)$ denotes the subset of real-valued $L^\infty$-functions with positive essential infimum. 
For $\sigma\in L^\infty_+(\Omega)$ the \emph{local Neumann-Dirichlet operator} is given by
\[
\Lambda(\sigma):\ \Ld^2(\Sigma)\to \Ld^2(\Sigma),\quad g\mapsto u_\sigma^g|_\Sigma,
\]
where $u_\sigma^g\in H^1_\diamond(\Omega)$ is the unique solution of
\[
 \int_\Omega \sigma\nabla u_\sigma^g\cdot\nabla v \dx
      =\int_\Sigma g v \dx[s] \quad \text{ for all } \quad v\in \Hd^1(\Omega).
\]
Motivated by the application of electrical impedance tomography we also refer to $g\in \Ld^2(\Sigma)$ as \emph{boundary current}, to $\Lambda(\sigma)g$ as \emph{voltage}, and to $\sigma\in L^\infty_+(\Omega)$ as \emph{conductivity}. 

A \emph{convex polytope} is the convex hull of finitely many points in $\R^d$.
We call $\sigma \in L^\infty(\Omega)$ \emph{piecewise polynomial} if there
exist convex polytopes $P_1,\ldots,P_k \subseteq \R^d$ and real
polynomials $p_1,\ldots,p_k$ on $\R^d$ such that
\[
  \sigma(x) = \sum_{i=1}^k p_i(x)\chi_{P_i}(x)   \qquad \text{for $x\in \Omega$ a.e.},
\]
where $\chi_{P_i}$ denotes the indicator function of $P_i$. We denote the set of all such functions by $\FF$ and set
$\FF_+ := \FF \cap L^\infty_+(\Omega)$.

Calder\'on \cite{Calderon1980} asked whether the full
Dirichlet-to-Neumann map determines the conductivity.
Kohn and Vogelius showed that boundary measurements determine a
smooth conductivity and all its derivatives at the boundary
\cite{kohn1984determining}. They subsequently proved uniqueness for
piecewise analytic conductivities \cite{kohn1985determining}.
In a three-dimensional half-space, Druskin proved uniqueness for
piecewise constant conductivities \cite{druskin1982unique} and for
continuous piecewise analytic conductivities \cite{druskin1985uniqueness}
from potential measurements for all source and receiver positions
on a surface patch. Uniqueness from the full boundary map was proved
for smooth conductivities in dimensions $d \geq 3$ by Sylvester and
Uhlmann \cite{sylvester1987global}, and for bounded, uniformly positive
conductivities in the plane by Astala and P\"aiv\"arinta
\cite{astala2006calderon}. On a smoothly bounded domain, finitely many local boundary measurements
give Lipschitz stability for conductivities with fixed ellipticity bounds
in a prescribed finite-dimensional vector space of piecewise analytic
functions \cite[Theorem~2.4]{harrach2019uniqueness}.

For conductivities of the form $1+\chi_D$, Friedman and Isakov
\cite{friedman1989uniqueness} showed that one boundary measurement
determines a convex polyhedron $D \Subset \Omega$ if its diameter
is smaller than its distance to $\partial\Omega$. On a bounded convex
$C^2$ domain, Barcel\'o, Fabes and Seo \cite{barcelo1994inverse}
removed this restriction by constructing a single boundary current
that works for every such polyhedron. In the plane, Seo
\cite{seo1996uniqueness} showed that two suitably chosen boundary
currents determine a possibly nonconvex polygonal inclusion of known
conductivity. For a spherical inclusion of known contrast in three dimensions, Kang
and Seo \cite{kang1999inverse} showed that the voltage corresponding
to any nonzero boundary current determines its center and radius.
Liu and Tsou \cite[Theorem~6.2]{liu2020stable} determined the
interfaces and conductivity values of a prescribed number of nested
convex polygonal layers from one partial boundary measurement,
provided the solutions satisfy an admissibility condition at the
vertices. 

We show that, in every dimension $d \geq 2$ and for every nonempty
relatively open $\Sigma \subseteq \partial\Omega$, one can choose a
single current on $\Sigma$ that distinguishes any two distinct
conductivities in $\FF_+$ from their voltages on $\Sigma$.
The two conductivities may have different polyhedral subdivisions,
with no a priori bound on the number of cells or the polynomial degrees. 
Moreover, the set of all such currents is generic in the sense that it is a
countable intersection of open dense subsets of $\Ld^2(\Sigma)$.
With probability one, a current drawn from any nondegenerate Gaussian
measure on $\Ld^2(\Sigma)$ distinguishes every pair of distinct
conductivities in $\FF_+$.

\begin{theorem}\label{thm:main1}
There exists $g\in \Ld^2(\Sigma)$ such that, 
\begin{equation}\label{eq:main_g}
 \text{for every }\sigma,\tau\in\mathcal F_+:\qquad
 \Lambda(\sigma)g=\Lambda(\tau)g
       \quad \text{ implies } \quad \sigma=\tau\ \text{a.e.\ in }\Omega.
\end{equation}
The set $G\subseteq \Ld^2(\Sigma)$ of all currents that fulfill \eqref{eq:main_g} is a countable intersection of open dense
subsets of $\Ld^2(\Sigma)$. In particular, $G$ is dense in $\Ld^2(\Sigma)$.
\end{theorem}

The result can also be stated in a stochastic version. A single
boundary current almost surely identifies piecewise polynomial
conductivities. For analytic conductivity models with $p$ parameters,
Alberti, Poletti, Sanna and Santacesaria \cite{alberti2026analytic}
showed that $2p+1$ random scalar measurements suffice almost surely
when the full boundary map determines the conductivity. In
\cite[Section~1.5]{alberti2026analytic} they asked whether a single
generic current suffices when its whole voltage trace is measured.
The following corollary answers this question for all piecewise
polynomial conductivities. In particular, it applies to the piecewise constant conductivities
on unknown polygonal partitions considered in
\cite[Section~3.1.2]{alberti2026analytic}.

A Borel probability measure $\mu$ on a real Hilbert space $H$ is called
a \emph{nondegenerate Gaussian measure} if, for $g$ drawn from $\mu$,
the real random variable $\langle g,h\rangle_H$ is normally distributed
with positive variance for every nonzero $h\in H$.

\begin{corollary}\label{cor:continuum}
Let $g$ be drawn from a nondegenerate Gaussian measure on
$\Ld^2(\Sigma)$. Then $g\in G$ with probability one.
\end{corollary}

\section{Proof of the main result}

\subsection{A dimension theoretical result}
Our proof utilizes the following dimension theoretical result, cf.\ Sauer, Yorke and Casdagli \cite[Remark~4.4 and Lemma~4.5]{sauer1991embedology} for a similar rank argument for Lipschitz maps between finite-dimensional
spaces.

\begin{lemma}\label{lem:open_and_dense}
Let $H$ be a real Hilbert space and let $Z\subset\R^n$ be nonempty
and compact. We write $\norm{\cdot}$ for the operator norm on $\LL(H)$, the Hilbert space norm on $H$,
and the Euclidean norm on $\R^n$. Let $A:Z\to\LL(H)$ be H\"older continuous in
operator norm with exponent $\alpha>0$, i.e., let $C>0$ satisfy
\[
  \norm{A(z)-A(z')} \leq C\norm{z-z'}^\alpha
  \qquad \text{for all } z,z'\in Z.
\]
If $\operatorname{rank}A(z)>n/\alpha$ for all $z\in Z$, then the set
\begin{equation}\label{eq:dense_set}
  \left\{g\in H:\min_{z\in Z}\norm{A(z)g}>0\right\}
\end{equation}
is open and dense in $H$. 
If $H$ is separable, this set also has
measure one for every nondegenerate Gaussian measure on $H$.
\end{lemma}

\begin{proof}
\begin{enumerate}[(a)]
\item Let $r$ be the smallest integer greater than $n/\alpha$.
For each $\hat z\in Z$, the rank assumption gives an $r$-dimensional
subspace $V\subset H$ on which $A(\hat z)$ is injective.
By compactness of the unit sphere in $V$ and continuity of
$A$, there exist a relatively open neighborhood $U$ of
$\hat z$ in $Z$ and a constant $c>0$ such that
\[
  \norm{A(z)v} \geq c \norm{v}
  \qquad \text{for all } z\in\overline{U},\  v\in V.
\]
We will prove that
\begin{equation}\label{eq:dense_set_local}
  \left\{g\in H:\min_{z\in \overline{U}}\norm{A(z)g}>0\right\} \quad \text{ is open and dense in $H$.}
\end{equation}
Then, the same follows for \eqref{eq:dense_set}, since finitely many such neighborhoods cover $Z$, and the set in \eqref{eq:dense_set} is the intersection of the corresponding sets in \eqref{eq:dense_set_local}. 

\item To prove \eqref{eq:dense_set_local}, let $\hat z$ be fixed, and its neighborhood $U\subseteq Z$, the constant $c>0$, and the finite-dimensional vector space $V\subseteq H$ denote the $\hat z$-dependent quantities constructed in (a).

For $g\in H$, and $z\in \overline U$, the equation $A(z)v=-A(z)g$ has at most one solution $v\in V$ since $A(z)$ is injective on $V$. Hence, we can define the mapping 
\[
\varphi_g:\ \DD(\varphi_g)\subseteq \overline{U} \to V, \quad z\mapsto \varphi_g(z),
\]
where $\varphi_g(z):=v$ is the unique solution of $A(z)v=-A(z)g$ in $V$, and 
$\DD(\varphi_g)$ consists of all $z\in \overline{U}$ for which such a solution exists. 

For all $z,z'\in \DD(\varphi_g)$,
\begin{align*}
 c\norm{\varphi_g(z)-\varphi_g(z')}  &\leq \norm{A(z)(\varphi_g(z)-\varphi_g(z'))}
 = \norm{(A(z')-A(z))(g+\varphi_g(z'))}\\
& \leq C \norm{z-z'}^\alpha \norm{g+\varphi_g(z')},
\end{align*}
and $\varphi_g(z')$ is bounded in $z'$ by
\[
c\norm{\varphi_g(z')}\leq \norm{A(z')\varphi_g(z')}\leq \norm{g} \max_{\zeta\in Z}\norm{A(\zeta)}.
\]

This shows that $\varphi_g$ is $\alpha$-H\"older continuous on $\DD(\varphi_g)$ which is a subset of $\R^n$.
By \cite[Proposition~2.3]{falconer2003fractal}, its image has Hausdorff
dimension at most $n/\alpha$. Since $n/\alpha<r=\dim V$, the image of $\varphi_g$ has
Lebesgue measure zero in $V$. A fortiori, this shows that there exist arbitrarily small vectors $v\in V$ which are not in the image of $\varphi_g$, so that
\[
A(z)(g+v)\neq 0 \quad \forall z\in \overline{U}, \quad \text{ and thus } \quad
\min_{z\in \overline{U}}  \norm{A(z)(g+v)}>0.
\]
This shows that the set in \eqref{eq:dense_set_local} is dense. 
Clearly, it is also open by continuity and compactness of $\overline U$.
\item Suppose that $H$ is separable and let $g$ be drawn from a
nondegenerate Gaussian measure on $H$. Choose an orthonormal basis
of eigenvectors of its covariance operator. The coordinates of $g$
in this basis are independent normal random variables with positive
variances.

Fix $\hat z\in Z$. Since the basis has dense span and
$\operatorname{rank}A(\hat z)\ge r$, we may choose $r$ basis vectors
whose images under $A(\hat z)$ are linearly independent. Let $V$ be
their span and choose the neighborhood $U$ as in (a). 

We write $g=g_V+g_\perp$ with $g_V\in V$ and $g_\perp\in V^\perp$.
Then $g_V$ and $g_\perp$ are independently distributed. Furthermore, 
coordinates of $g_V$ in the chosen basis of $V$ are independent
normal random variables with positive variances. Their joint density
is the product of their normal densities, so $g_V$ belongs to any
given Lebesgue null set in $V$ with probability zero.

Fix $x\in V^\perp$. The set of all $v\in V$ for which
$A(z)(x+v)=0$ for some $z\in\overline U$ is the image of $\varphi_x$.
By (b), this image has Lebesgue measure zero, so that, for fixed $x$,
\[
\mathbb P \left(
      \min_{z\in\overline U}\norm{A(z)(x+g_V)}=0
    \right)=0.
\]

Since $g_\perp$ and $g_V$ are independent, their joint distribution
is the product of their distributions. Integrating the preceding
identity with respect to the distribution of $g_\perp$ thus gives
\[
  \mathbb P\!\left(\min_{z\in\overline U}\norm{A(z)g}=0\right)=0.
\]

Finitely many such neighborhoods cover $Z$, so the set in
\eqref{eq:dense_set} has probability one.
\end{enumerate}
\end{proof}

\subsection{Monotonicity and localized potentials}

To apply Lemma~\ref{lem:open_and_dense}, we use the monotonicity and localized potentials arguments
from \cite{harrach2013monotonicity,harrach2019monotonicityb} to show that differences of
local Neumann-Dirichlet operators and their directional derivatives
have infinite rank. 

We first show that every nonzero piecewise polynomial function has a definite sign on a set that can be reached from $\Sigma$.

\begin{lemma}\label{lem:local_definiteness}
Let $h \in \FF$ be nonzero. After replacing $h$ by $-h$ if necessary, there exist a relatively open set $U \subseteq \overline\Omega$ and an open ball $B \Subset U \cap \Omega$ such that $U \cap \Sigma \neq \emptyset$, $U \cap \Omega$ is connected, and
\[
  h \geq 0 \quad \text{a.e.\ in } U \cap \Omega, \qquad \operatorname*{ess\,inf}_{x \in B} h(x) > 0.
\]
\end{lemma}
\begin{proof}
For piecewise-analytic conductivities on a smoothly bounded domain this is proven in \cite[Theorem~A.1 and Corollary~A.2]{harrach2013monotonicity}. For piecewise polynomial conductivities the proof extends to
Lipschitz domains by the following argument.

Possibly shrinking $\Sigma$ and reorienting and renumbering coordinates, 
we can assume that $\Sigma$ is the graph of a Lipschitz function $f$ on an
open ball $D \subseteq \R^{d-1}$ and that, for some $\epsilon > 0$,
the points $(x',f(x') + t)$ with $x' \in D$ and $0 < t < \epsilon$
lie in $\Omega$, and each $\chi_{P_i}$ is constant on this set, so that $h$ agrees with a polynomial $p$ on this set.
 If the polynomial $p$ on
this polytope is nonzero, the first coefficient in the expansion of
$p(x',f(x') + t)$ in powers of $t$ that is not identically zero is
bounded away from zero on an open ball in $D$. It therefore
determines the sign of $p$ for all sufficiently small $t > 0$.
This gives the boundary step of \cite[Lemma~A.4]{harrach2013monotonicity}.
If $p$ vanishes identically, the remaining argument in the proof of
\cite[Theorem~A.1]{harrach2013monotonicity} applies since it uses
only balls inside $\Omega$.
\end{proof}

\begin{lemma}\label{lem:inf_rank}
For any two distinct $\sigma,\tau\in\FF_+$, the operator
$\Lambda(\tau)-\Lambda(\sigma)$ has infinite rank.
For every $\sigma\in\FF_+$ and every nonzero $h\in\FF$, the operator
$\Lambda'(\sigma)h$ also has infinite rank.
\end{lemma}
\begin{proof}
Let $\sigma \in \FF_+$, let $h \in \FF$ be nonzero, and let
$V \subseteq \Ld^2(\Sigma)$ be a finite-dimensional subspace.
After replacing $h$ by $-h$ if necessary, choose $U$ and $B$
as in Lemma~\ref{lem:local_definiteness}. Since $\sigma$ is piecewise
polynomial, it satisfies the unique continuation property as stated in \cite[Section~2.1]{gebauer2008localized}.
Applying the range argument in
\cite[proof of Theorem~4.1]{harrach2019monotonicityb} to the virtual measurement operators in \cite[proof of Theorem~3.6 and
Section~4.3]{harrach2013monotonicity}, we obtain a sequence of currents
$g_j \in V^\perp$ with localized potentials $u_\sigma^{g_j}\in \Hd^1(\Omega)$ that fulfill
\[
  \int_B |\nabla u_\sigma^{g_j}|^2 \dx \to \infty
  \qquad \text{and} \qquad
  \int_{\Omega \setminus U} |\nabla u_\sigma^{g_j}|^2 \dx \to 0.
\]
By the choice of $U$ and $B$ and the derivative formula \cite[Sections~2.1 and~4.3]{harrach2013monotonicity}, it follows
that, for all sufficiently large $j$, $g=g_j\in V^\perp$ fulfills
\[
  -\langle g,(\Lambda'(\sigma)h)g\rangle
  = \int_\Omega h\,|\nabla u_\sigma^{g}|^2 \dx > 0.
\]
As we can find such a current $g\in V^\perp$ for every finite dimensional subspace $V$, $\Lambda'(\sigma)h\in \LL(\Ld^2(\Sigma))$ must have infinite rank.

For distinct $\sigma,\tau \in \FF_+$, set $h=\sigma-\tau$.
Subtracting the two sums in the definition of $\FF$ shows that
$h \in \FF$. After interchanging $\sigma$ and $\tau$ if necessary,
apply the preceding construction with $h=\sigma-\tau$ and
background conductivity $\sigma$. Thus, we find $g \in V^\perp$ as above, and the monotonicity estimate \cite[Lemma~3.1]{harrach2013monotonicity} gives
\[
  \langle g,(\Lambda(\tau) - \Lambda(\sigma))g\rangle
  \geq \int_\Omega (\sigma - \tau)\,|\nabla u_\sigma^g|^2 \dx > 0.
\]
Again, as this holds true for every finite dimensional subspace $V$, $\Lambda(\tau) - \Lambda(\sigma)$ must have infinite
rank.
\end{proof}

\subsection{Parametrizations of piecewise polynomial conductivities}

We next recall that the local Neumann-Dirichlet operator depends
H\"older continuously on the conductivity in the $L^1(\Omega)$ norm.
\begin{lemma}\label{lem:holder}
For $0<a<b$, there are $C,\alpha>0$ depending only on $\Omega,d,a,b$
such that, for all $\sigma,\tau\in\FF_+$ with $a\le\sigma,\tau\le b$ almost everywhere in $\Omega$, we have
\begin{equation}\label{eq:holder}
 \norm{\Lambda(\sigma)-\Lambda(\tau)}_{\LL(\Ld^2(\Sigma))}
       \le C\norm{\sigma-\tau}_{L^1(\Omega)}^\alpha .
\end{equation}
\end{lemma}
\begin{proof}
Rondi \cite[Corollary~4.3 and Remark~4.4]{rondi2008regularization}
proves \eqref{eq:holder} on the full boundary. For local data, extend
the current by zero and restrict the resulting voltage to $\Sigma$,
subtracting its mean there. These operation have $L^2$ operator norm
at most one, so the same estimate holds.
\end{proof}

To combine Lemma~\ref{lem:open_and_dense} and \ref{lem:inf_rank}, it remains to construct a parametrization of the piecewise polynomial conductivities with finitely many parameters. 

\begin{lemma}\label{lem:single_parametrization}
There exist an infinite set $N \subseteq \N$ and, for each $n \in N$, a Lipschitz map
\[
  \psi_n:\ [-n,n]^n \to \FF \subseteq L^1(\Omega)
\]
such that the images $\psi_n([-n,n]^n)$ are increasing with $n$ and
\[
  \FF = \bigcup_{n \in N} \psi_n([-n,n]^n).
\]
\end{lemma}
\begin{proof}
For $k \in \N$, consider $k$ polytopes $P_1,\ldots,P_k$, each given as the convex hull of $k$ points in $\R^d$, and $k$
polynomials $p_1,\ldots,p_k$ of total degree at most $k$. 
We collect all point coordinates and polynomial coefficients (in the monomial basis) in a vector $z \in \R^n$, where
$
  n := k^2 d + k\binom{d+k}{d},
$
and let $N$ be the set of these dimensions.

Thus, for $n\in N$, $z\in \R^n$ determines the polytopes $P_1^{(n)}(z),\ldots,P_k^{(n)}(z)$, the polynomials $p_1^{(n)}(z),\ldots,p_k^{(n)}(z)$, and the
piecewise polynomial 
\[
\psi_n(z) := \sum_{i=1}^k p_i^{(n)}(z) \chi_{P_i^{(n)}(z)}\in \FF.
\]
Any piecewise polynomial represented for one $k$ can also be represented for every larger $k$ by repeating generating points, and setting additional polynomial coefficients to zero. Since $n$ increases with $k$, this gives
\[
  \psi_n([-n,n]^n) \subseteq \psi_m([-m,m]^m)
  \quad \text{for all } n,m \in N \text{ with } n < m.
\]
Every $\sigma \in \FF$ has such a finite representation, and for
sufficiently large $k$ all its point coordinates and coefficients
lie in $[-n,n]$. Hence, 
\[
\FF = \bigcup_{n \in N} \psi_n([-n,n]^n).
\]

It remains to show that $\psi_n$ is Lipschitz. Fix $n \in N$, let $z,z' \in [-n,n]^n$ and set $\delta := \norm{z-z'}$. 
Then, the polygons $P_i^{(n)}(z)$ and $P_i^{(n)}(z')$ are convex hulls of points with distance at most $\delta$, 
so that their Hausdorff distance is also at most $\delta$. Moreover, both polytopes lie in $[-n,n]^d$
and hence have diameter at most $2n\sqrt{d}$. Groemer's estimate
\cite[inequality~(1)]{groemer2000symmetric} therefore gives
\[
  \norm{\chi_{P_i^{(n)}(z)} - \chi_{P_i^{(n)}(z')}}_{L^1(\Omega)}
  \leq C\delta.
\]

Since $\Omega$ is bounded, all monomials of degree at most $k$
are bounded on $\Omega$. The coefficients of $p_i^{(n)}(z)$ are
bounded by $n$ and change by at most $\delta$. Thus
\[
  \norm{p_i^{(n)}(z)}_{L^\infty(\Omega)} \leq C,
  \qquad
  \norm{p_i^{(n)}(z)-p_i^{(n)}(z')}_{L^\infty(\Omega)}
  \leq C\delta,
\]
with constants independent of $z$ and $z'$. Combining these
estimates for each summand and summing over $i$ gives
\[
  \norm{\psi_n(z)-\psi_n(z')}_{L^1(\Omega)}
  \leq C\norm{z-z'},
\]
which proves Lipschitz continuity.
\end{proof}

\begin{lemma}\label{lem:parametrization}
Let $N$ and the maps $\psi_n$ be as in
Lemma~\ref{lem:single_parametrization}. For each $n \in N$, let
$Z_n$ consist of all pairs $(z,w) \in [-n,n]^n \times [-n,n]^n$
such that
\[
  1/n \leq \psi_n(z),\psi_n(w) \leq n \quad \text{a.e.\ in } \Omega,
  \qquad
  \norm{\psi_n(z)-\psi_n(w)}_{L^1(\Omega)} \geq 1/n.
\]
Then $Z_n$ is compact, the map
$(z,w) \mapsto (\psi_n(z),\psi_n(w))$ is Lipschitz from $Z_n$
into $L^1(\Omega) \times L^1(\Omega)$, and
\[
  \bigcup_{n \in N}
  \{(\psi_n(z),\psi_n(w)) : (z,w) \in Z_n\}
  = \{(\sigma,\tau) \in \FF_+ \times \FF_+ : \sigma \neq \tau\}.
\]
\end{lemma}

\begin{proof}
The map $(z,w) \mapsto (\psi_n(z),\psi_n(w))$ is Lipschitz by
Lemma~\ref{lem:single_parametrization}. The pointwise bounds are
preserved under $L^1(\Omega)$ convergence, since a subsequence
converges almost everywhere. The $L^1(\Omega)$ distance is
continuous. Hence $Z_n$ is a closed subset of the compact cube
$[-n,n]^{2n}$.

Every pair represented in $Z_n$ consists of distinct functions
in $\FF_+$. Conversely, let $\sigma,\tau \in \FF_+$ be distinct.
Since the images in Lemma~\ref{lem:single_parametrization} are
increasing and cover $\FF$, both functions belong to
$\psi_n([-n,n]^n)$ for all sufficiently large $n \in N$.
They are bounded and uniformly positive, and
$\norm{\sigma-\tau}_{L^1(\Omega)} > 0$. Thus, for all sufficiently
large $n \in N$, any parameters representing $\sigma$ and $\tau$
form a pair in $Z_n$.
\end{proof}

\subsection{Proof of Theorem~\ref{thm:main1} and
Corollary~\ref{cor:continuum}}

For each $n \in N$ with $Z_n \neq \emptyset$, let $G_n$ be the set
of all $g \in \Ld^2(\Sigma)$ such that
\[
  \Lambda(\psi_n(z))g \neq \Lambda(\psi_n(w))g
  \qquad \text{for all } (z,w) \in Z_n.
\]
By Lemma~\ref{lem:parametrization}, $G$ is the countable
intersection of these sets.

On each such $Z_n$, the map
\[
  (z,w) \mapsto \Lambda(\psi_n(z))-\Lambda(\psi_n(w))
\]
is H\"older continuous in operator norm by
Lemmas~\ref{lem:holder} and~\ref{lem:parametrization}.
Every operator in its image has infinite rank by
Lemma~\ref{lem:inf_rank}, since $\psi_n(z) \neq \psi_n(w)$
for all $(z,w) \in Z_n$. By compactness of $Z_n$, a current
belongs to $G_n$ if and only if the minimum in
\eqref{eq:dense_set} for this map is positive.
Lemma~\ref{lem:open_and_dense} therefore shows that each $G_n$
is open and dense. Their countable intersection $G$ is dense
by Baire's theorem. This proves Theorem~\ref{thm:main1}.

Let $\mu$ be a nondegenerate Gaussian measure on $\Ld^2(\Sigma)$.
Since $\Ld^2(\Sigma)$ is separable, Lemma~\ref{lem:open_and_dense}
also gives $\mu(G_n)=1$ for each of these sets. Hence $\mu(G)=1$,
which proves Corollary~\ref{cor:continuum}.

\backmatter
\section*{Statements and declarations}
\noindent\textbf{Use of generative AI.}
The author acknowledges the use of OpenAI Codex which was greatly helpful in searching the
literature, developing the mathematical results, and writing up the manuscript. The final version of the manuscript was written by the author, and the author takes full responsibility for it.

\bibliography{literatur}
\end{document}